\documentclass[12pt]{amsart}
\usepackage{amsmath,amssymb,amsthm,amscd,stmaryrd}
\usepackage[text={160mm,230mm},centering,headsep=2mm,footskip=5mm]{geometry}
\usepackage[dvipsnames]{xcolor}
\usepackage[colorlinks=true,linkcolor=RoyalBlue,citecolor=Mahogany,pagebackref]{hyperref}
\usepackage{graphicx}
\usepackage{tikz}
\usetikzlibrary{patterns}
\usepackage[all]{xy}
\SelectTips{cm}{10}
\everyxy={<2.5em,0em>:} 

\usepackage{enumerate}
\usepackage{nicefrac}

\newcounter{CountAlpha}

\theoremstyle{theorem}

\newtheorem{Thm}{Theorem}[section]
\newtheorem{Lem}[Thm]{Lemma}
\newtheorem{Cor}[Thm]{Corollary}

\theoremstyle{definition}
\newtheorem{Def}[Thm]{Definition}

\newtheorem{Rk}[Thm]{Remark}

\newtheorem{Obs}[Thm]{Observation}

\newtheorem{Constr}[Thm]{Construction}

\newcommand{\car}{\operatorname{char}}

\newcommand{\conv}{\operatorname{conv}}
\newcommand{\ord}{\operatorname{ord}}

\newcommand{\Spec}{\operatorname{Spec}}
\newcommand{\Dir}{\operatorname{Dir}}
\newcommand{\Rid}{\operatorname{Rid}}

\newcommand{\ini}{\operatorname{in}}
\newcommand{\gr}{\operatorname{gr}}

\newcommand{\gqz}{{\geq 0}}

\newcommand{\IA}{\mathbb{A}}

\newcommand{\IR}{\mathbb{R}}
\newcommand{\IQ}{\mathbb{Q}}
\newcommand{\IZ}{\mathbb{Z}}

\newcommand{\cD}{\mathcal{D}}

\newcommand{\cI}{\mathcal{I}}

\newcommand{\cP}{\mathcal{P}}

\newcommand{\cS}{\mathcal{S}}

\newcommand{\cX}{\mathcal{X}}

\newcommand{\mm}{M}

\newcommand{\blue}[1]{{\color{blue} #1}}

\numberwithin{equation}{section}

\begin{document}

\title{An interpretation for a polyhedron of a pair as Hironaka polyhedron}

\makeatletter
\@namedef{subjclassname@2020}{\textup{2020} Mathematics Subject Classification}
\makeatother


\author{Bernd Schober}
\address{\tiny None. 
(Hamburg, Germany)}
\email{schober.math@gmail.com}

\date{\today}	

\begin{abstract}
	Pairs consisting of an ideal and a positive integer 
	naturally appear within the study of singularities.
	One role of the integer is to control the transform of the ideal along a blow-up. 
	For example,
	such pairs arise
	when building an inductive framework for proving resolution of singularities or when considering principalization problems. 
	In order to deduce refined invariants from them, the author introduced the notion of a characteristic polyhedron of a pair which adapts Hironaka's construction of a characteristic polyhedron of an ideal to the setting of pairs.  
	
	We establish a method to view a characteristic polyhedron of a pair as the Hironaka characteristic polyhedron of a suitably constructed ideal. 
	As a consequence, we deduce that it is possible to determine the characteristic polyhedron of a pair without passing to the completion under mild conditions on the singularity.
\end{abstract}

\maketitle


\section{Introduction}

Polyhedra appear in different aspects in the study of singularities. 
Hironaka's characteristic polyhedron of an ideal \cite{HiroCharPoly} 
is a combinatorial object providing invariants on a given singularity
which helped to prove desingularization of surface singularities in any characteristic 
\cite{Hiro-Bowdoin,CosSurface,CJS}, see also \cite{CS-dim2}.
In the proof of resolution of threefolds by Cossart and Piltant \cite{CP-three,CP-arithm}, 
variants of the Hironaka characteristic polyhedron appear. 
While in \cite{CJSch}, Cossart, Jannsen and the author investigated which information extracted from the Hironaka characteristic polyhedron are invariants of the singularity, in particular are not depending on an embedding. 

The author introduced in his thesis \cite{Sch-Thesis}
the notion of a characteristic polyhedron of a pair
which is a variant of Hironaka's polyhedron of an ideal taking additionally into account a given positive integer.
For background on pairs and idealistic exponents, which are closely connected to the latter, we refer to Hironaka's works \cite{HiroIdExp,HiroKorean}.
Their characteristic polyhedron was motivated by the task to deduce an interpretation for the invariant for resolution of singularities in characteristic zero by Bierstone and Milman \cite{BM} in terms of polyhedra.
We also refer to the corresponding articles \cite{Sch-Id,Sch-BM} for details.
Incorporating the perspective of \cite{ATW_jems,ATW_weighted}, 
Abramovich, Quek, and the author developed
a generalization of the construction of the invariant in \cite{Sch-BM}
to positive characteristic introducing weighted polyhedra of pairs 
and investigated the behavior along weighted blow-ups
in \cite{AQS3}.
 
A different weighted variant of the Hironaka characteristic appeared in the characterization of irreducible quasi-ordinary hypersurface singularities in characteristic zero by Mourtada and the author in  \cite{MS18}.
Its generalization to positive characteristic lead to the introduction of Teissier singularities by the same authors in \cite{MS25, MS26}.
 
\medskip  

In the present work we deduce an interpretation of the characteristic polyhedron of a pair
(Definition~\ref{Def:poly_Jb})
as a Hironaka characteristic polyhedron of an ideal
(Definition~\ref{Def:poly}):

\begin{Thm}
	\label{Thm:PairAsHiro}
	Let $ R $ be an excellent regular local ring with maximal ideal $ M $ and residue field $ K $.
	Let $ (\cI, b )  $ be a pair on $ R $ with $ b \in \IZ_+ $ and $ \cI \subset M^b $ a non-zero ideal in $ R $. 
	Let $ (u) = (u_1,\ldots, u_e) $ be a system of elements that can be extended to a regular system of parameters and such that the dimension of the directrix of $ ( \cI \cdot R /(u) , b ) $ at the maximal ideal is zero.
	Then, there exist an excellent regular local ring $ S $ with maximal ideal $ N $ and a non-zero ideal $ J \subset N $ such that
	$ S/N \cong K $, 
	$ R \subseteq S $,
	and
	the 
	characteristic polyhedron $ \Delta ((\cI,b);u) $ of the pair $ (\cI,b) $ coincides with the
	Hironaka characteristic polyhedron $ \Delta(J;u) $ of the ideal $ J $, 
	i.e.,
	\[
		\Delta ((\cI,b);u) = \Delta(J;u).
	\]
\end{Thm}

For the precise definition of the notion of the directrix, we refer to Definition~\ref{Def:Dir(I,b)}. 

\medskip  

When studying the structure and behavior of characteristic polyhedra 
(for example, to determine centers to blow-up or to understand the transform of the polyhedra along a blow-up)  
it is crucial to have a description in terms of an explicit system of generators and regular system of parameters. 
Results in this direction have already been proven by Hironaka in \cite{HiroCharPoly} 
(recalled in Theorem~\ref{Thm:HiroCharPoly})
and by the author \cite{Sch-Id} 
(recalled in Theorem~\ref{Thm:CharPoly=ProjPoly})
for the respective characteristic polyhedron, but both require to pass to the $ M $-adic completion of $ R $.  

For applications, 
it may be necessary to avoid the passage to the completion, 
for example in \cite{CP-three,CP-arithm} or in \cite{AQS3} where constructed centers have to be algebraic and not formal. 
For the Hironaka characteristic polyhedron Cossart and Piltant proved a first result on this in \cite{CP-Compl}.
This was later generalized to a wide range of excellent regular local rings and ideals in \cite{CS-Compl},
as we recall in Theorem~\ref{Thm:CharCompl}.
Using Theorem~\ref{Thm:PairAsHiro}, we are able to extend these results to characteristic polyhedra of pairs:

\begin{Cor}
	\label{Cor:completion} 
	Let the notation be as in Theorem~\ref{Thm:PairAsHiro}.
	Set $ \cX := \Spec (R/\cI) $,
	$ R' := R/(u) $, $ M' := M \cdot R' $, 
	and $ \cI' := \cI \cdot R' $. 
	Assume that one of the following conditions holds:
	\begin{enumerate}[(i)]
		\item  
		$ R $ is Henselian.
		
		\item 
		$ \dim (\Rid_{M'}(\cI',b)) = \dim (\Dir_{M'}(\cI',b)) $ or
		$ \car(K) \geq \frac{\dim(\cX) + \dim(S)-\dim(R)}{2}  + 1 $. 
		  
		\item
		$ R = R_0 [y_1, \ldots, y_r]_M $ for an excellent  regular local ring $ R_0 $
		and there exists a system of generators $ (f_1, \ldots, f_m ) $ of $ \cI $ such that $ f_i \in  R_0 [y_1, \ldots, y_r] $ and
		$ f_i \mod (u) $ is zero or homogeneous of degree $ b $. 
	\end{enumerate}
	Then, there exists $ (z) = (z_1, \ldots, z_r) $ extending $ (u) $ to a regular system of parameters for $ R $ such that
	$
		\Delta((\cI,b);u ) = \Delta((\cI,b);u;z) . 
	$
\end{Cor}

For the definition of the ridge  $ \Rid_{M'}(\cI',b) $ and directrix $ \Dir_{M'}(\cI',b) $, 
see Definition~\ref{Def:Dir(I,b)}. 

\medskip

Additional to this application of Theorem~\ref{Thm:PairAsHiro},
we outline a connection between $ (\cI,b) $ and $ \Spec(S/J) $ from the perspective of resolution of singularities in Observation~\ref{Obs:resolve}.

\subsubsection*{Summary of content}
After recalling background on the characteristic polyhedron of a pair in Section~\ref{Sec:Pairs} and of an ideal in Section~\ref{Sec:Hiro},
we prove Theorem~\ref{Thm:PairAsHiro} in Section~\ref{Sec:Pairs_to_Hiro}.


\subsubsection*{Acknowledgments} 
The author thanks 
Dan Abramovich, Vincent Cossart, Olivier Piltant, Ming Hao Quek, and Tobias Sitte
for discussions related to the topic of this work.

\subsubsection*{AI statement}
No generative AI was involved in the preparation of the article.

\section{Characteristic polyhedron of a pair}
\label{Sec:Pairs}

We begin by recalling some background on the characteristic polyhedron of a pair \cite{Sch-Id} and the results which are relevant for our goal.
For more details on pairs, idealistic exponents and their polyhedra, we refer the interested reader to \cite{HiroIdExp,HiroKorean,Sch-Id}.

\medskip  

Let $ R $ be an excellent regular local ring of dimension $ n $ with maximal ideal $ M $ and residue field $ K = R/M $. 
The corresponding graded ring of $ R $ at $ M $ 
is given as 
$ \gr_M(R) := \bigoplus_{q \in \IZ_{\geq 0}} M^q/ M^{q+1} $.
For a given regular system of parameters $ (x_1, \ldots, x_n) $ for $ R $, 
we have $ \gr_M(R) \cong K [X_1, \ldots, X_n] $ 
where $ X_i := x_i \mod M^2 $ denotes the image of $ x_i $ in $ \gr_M(R) $, for $ i \in \{ 1, \ldots, n \} $. 

Let $ (\cI,b) $ be a {\em pair} where 
$ \cI \subset R $ is a non-zero ideal contained in $ M $ and $ b \in \IZ_+ $ is a positive integer
such that $ \cI \subset M^b $.
The latter means that 
\[  
	\ord_M(\cI) = \sup\{ k \in \IZ_{\geq 0} \mid \cI \subseteq M^k \} \geq b .
\] 
Hence, $ \cI \subset M^b $ is a reasonable assumption since $ (\cI,b) $ is called {\em resolved} if $ \ord_M(\cI) < b $.  

\begin{Def} 
	\label{Def:ini_b}
		The {\em initial ideal of $ (\cI,b) $ at $ M $} is the homogeneous ideal 
		\[
		\ini_M(\cI,b) := \cI \mod M^{b+1}
		\subset \gr_M(R). 
		\]
		Analogously, we define $ \ini_M(f,b) := f \mod M^{b+1} $ for $ f \in \cI $. 
\end{Def} 

Here, the assumption  $ \cI \subset M^b $ is used as the ideal would not be homogeneous otherwise.
Clearly, $ \ini_M(\cI,b) = (0) $ if $ \ord_M(\cI) > b $.
So, the interesting case will be when $ \ord_M(\cI) = b $.

\medskip  

The affine space $ \IA_K^n $ is equipped with a natural additive group structure.
For a cone in $ \IA_K^n $, this leads to the notion of its directrix
(see \cite[Ch.~II {\S}4, Lemma~10]{Hiro64} or \cite[Lemma~2.7 and Definition~2.8]{CJS})
and its ridge (see \cite[D\'efinition~5.2, p.~I-24]{G1}, \cite[1.5, p.~203]{G2}, or \cite{BHM}):

\begin{Def}
	\label{Def:Dir(I,b)}
	Let $ I \subset A := K[X_1, \ldots, X_n] $ be a homogeneous ideal.
	Denote by $ C(I) := \Spec(A/I)  \subset \Spec(A) \cong \IA_K^n $ the corresponding cone. 
	\begin{enumerate}
		\item 
		The {\em directrix of $ I $}
		is the largest linear subgroup $ \Dir(I) $ of $ \IA_K^n $ leaving the cone $ C(I) $ stable under translation, 
		i.e.,
		$ C(I) + \Dir(I) = C(I) $. 
		
		\item 
		The {\em ridge of $ I $}
		is the largest additive subgroup $ \Rid(I) $ of $ \IA_K^n $ leaving the cone $ C(I) $ stable under translation,
		 i.e.,
		$ C(I) + \Rid(I) = C(I) $.  
	\end{enumerate}
	 
	The {\em directrix (resp.~ridge) of a pair $ (\cI,b) $ at $ M $},
	denoted by $ \Dir_M(\cI,b) $ (resp.~$ \Rid_M(\cI,b) $),
	is defined as the directrix (resp.~ridge) of 
	$ \ini_M(\cI,b) \subset  \gr_M(R) $. 
\end{Def}

In other words, the directrix of a homogeneous ideal $ I \subset K[X_1, \ldots, X_n] $
corresponds to the minimal set of variables $ (Y_1, \ldots, Y_r) $ such that there exists a system of generators for $ I $ contained in $ K[Y_1,\ldots, Y_r] $,
i.e., $ (I \cap K[Y_1,\ldots, Y_r]) \cdot K[X_1, \ldots, X_n] = I $.

On the other hand, the ridge of $ I $ corresponds to the minimal set of additive polynomials $ (\sigma_1, \ldots, \sigma_\tau) $ such that there exists a system of generators for $ I $ contained in $ K[\sigma_1,\ldots, \sigma_\tau] $,
i.e., $ (I \cap K[\sigma_1,\ldots, \sigma_\tau]) \cdot K[X_1, \ldots, X_n] = I $.

\medskip

Let $ (u) = (u_1, \ldots, u_e) $ 
be a system of elements in $ R $ 
which can be extended to a regular system of parameters for $ R $. 
We use the abbreviation 
\[
R' := R/ (u),
\quad
M' := M \cdot R',
\quad
\mbox{and}
\quad
\cI' := \cI \cdot R'.
\]

Whenever we fix such a system of elements $ (u) $, we suppose that 
\begin{equation}
	\label{eq:dimDirId}  
	\dim(\Dir_{M'}(\cI',b)) = 0 .
\end{equation} 
The necessity for this assumption in the context of polyhedra of pairs is discussed in \cite[Example~3.12]{Sch-Id}.  

Let $ (y) = (y_1, \ldots, y_r) $ be such that $ (u,y) $ is a regular system of parameters. 
As proven by Cossart and Piltant in \cite[Proposition~2.1]{CP-arithm},
every element $ f \in R $ has a {\em finite} expansion 
\begin{equation}
	\label{eq:CP}
	f = \sum_{(A,B) \in \IZ_\gqz^{e+r}} C_{A,B} u^A y^B,
	\quad C_{A,B} \in R^\times \cup \{ 0 \},
	\quad \mbox{ where } u^A y^B = \prod_{i=1}^e u_i^{A_i} \prod_{j=1}^r y_j^{B_j}.
\end{equation}

\begin{Def}
	\label{Def:poly_Jb}
	Fix $ (u) $ such that \eqref{eq:dimDirId} holds.
	\begin{enumerate}[(1)]
		
		\item\label{it:ProjPolyJb}
		Let $ (y) $ be a system of elements such that $ (u,y) $ is a regular system of parameters for $ R $
		and 
		let $ ( f ) = (f_1, \ldots, f_m) $ be a system of generators for $ \cI $.
		For $ i \in \{ 1, \ldots, m \} $,
		consider expansions
		$ f_i = \sum_{(A,B)} C_{A,B,i} u^A y^B $ as in \eqref{eq:CP}. 
		The {\em projected polyhedron of the pair $  (\cI,b) $ with respect to $ (u,y) $} is defined as
		\[
			\Delta((\cI,b);u;y)
			:= 
			\conv 
			\left( 
			\left\{
			\ 
			\frac{A}{b - |B|} + \IR_{\geq 0}^e 
			\ \, \bigg| \ \,   
			C_{A,B,i} \neq 0 
			\mbox{ and } |B| < b 
			\   
			\right\}
			\right) ,
		\]
		where $ \conv (\cS) \subset \IR_{\geq 0}^e $ denotes the smallest closed convex subset containing a given set $ \cS \subset
		\IR_{\geq 0}^e $.  
		
		\item \label{it:CharPolyJb}
		The {\em characteristic polyhedron of the pair $ (\cI,b) $ with respect to $ ( u ) $} is defined
		as the intersection over all projected polyhedra $ \Delta((\cI,b);u;y) $ with the choice of $ (y) $ varying, 
		\[
			\Delta((\cI,b);u) := \bigcap_{(y)} \Delta((\cI,b);u;y) \subset  \IR_{\geq 0}^e .
		\]
	\end{enumerate}
\end{Def}

The reader may have realized that the choice of the system of generators $ (f) $ is not indicated in the notation $ \Delta((\cI,b);u;y) $.
Indeed, the polyhedron is independent of the choice of $ (f) $, as proven in \cite[Corollary~3.4]{Sch-Id}. 

In \cite[Proposition~3.3]{Sch-Id}, the terminology of ``projected" polyhedra is justified since $ \Delta((\cI,b);u;y) $ is a suitable projection of the Newton polyhedron of $ (\cI,b) $ which is determined by the points $ (A,B)/b $ (\cite[Definition~3.1]{Sch-Id}).

If we admit passing to the $ M $-adic completion of $ R $,
it is possible to realize the characteristic polyhedron as a projected polyhedron:

\begin{Thm}[{\cite[Theorem~3.15]{Sch-Id}}]
	\label{Thm:CharPoly=ProjPoly}
	Let $ (R,M, K) $ be an excellent regular local ring, 
	$ \cI \subset {\mm} $ be a non-zero ideal,
	and 
	$ (u)  $ be a system of regular elements in $ R $ such that \eqref{eq:dimDirId} holds.
	Set
	$ b := \ord_M(\cI) $.
	Then, there is a system of elements 
	$ ( \widehat y ) $ in the $ M $-adic completion $ \widehat R $ of $ R $ 
	such that $ (u, \widehat y ) $ is a regular system of parameters for $ \widehat R $,
	and 
	\[
		\Delta ( (\cI \widehat R, b); u; \widehat y) =  \Delta ((\cI,b);u). 
	\]
\end{Thm}


Note that if $ b < \ord_M(\cI) $,
there is not much to prove in Theorem~\ref{Thm:CharPoly=ProjPoly}
since $ \ini_{M'}(\cI',b) $ is the zero ideal.
The latter and \eqref{eq:dimDirId} imply that $ (u) $ has to be a regular system of parameters for $ R $ and so $ (y) $ is empty.

\medskip  

Sometimes the notion of pairs is extended to $ (\cI, b) $ with $ b \in \IQ_+ $ a positive rational number. 
Since we have $ \Delta((\cI,b);u;y) = \Delta((\cI^a,ab);u;y) $ for all $ a \in \IZ_+ $
by \cite[Lemma~4.1(1)]{Sch-Id},
it is sufficient to assume $ b \in \IZ_+ $ for our considerations.

\section{Hironaka's characteristic polyhedron}
\label{Sec:Hiro}

Next, we briefly introduce the notion of Hironaka's characteristic polyhedron \cite{HiroCharPoly} and the results which are relevant for our goal.
For more details on Hironaka's characteristic polyhedron,
we refer to the literature, e.g.~\cite{HiroCharPoly,CJS,CJSch,CS-Compl}.

\medskip  

As in Section~\ref{Sec:Pairs}, 
let $ (R, M, K) $ be an excellent regular local ring of dimension $ n $.
Let $ J \subset R $ be a non-zero ideal contained in $ M $.

\begin{Def} 
	\phantomsection
	\label{Def:ini}
	\begin{enumerate}[(1)]
	\item 
	\label{it:ini}
	Let $ f \in R \smallsetminus \{ 0 \} $ be a non-zero element.
	Set $ d := \ord_M(f) \in \IZ_{\geq 0} $.  
	The {\em initial form of $ f $ at $ M $} is defined as 
	\[  
		\ini_M(f) := f \mod M^{d+1} \in \gr_M(R) .
	\] 

	\item 
	The {\em initial ideal of $ J $ at $ M $} is the homogeneous ideal in $ \gr_M(R) $ generated by the initial forms of all $ f \in J \smallsetminus \{0\} $,
	\[
		\ini_M(J) := ( \ini_M(f) \mid f \in J ) 
		\subset \gr_M(R). 
	\]

	\item 
	The {\em directrix (resp.~ridge) of the ideal $ J $ at $ M $},
	denoted by $ \Dir_M(J) $ (resp.~$ \Rid_M(J) $),
	is defined as the directrix (resp.~ridge) of 
	$ \ini_M(J) \subset  \gr_M(R) $. 
	\end{enumerate}
\end{Def}

	Let $ (u) = (u_1, \ldots, u_e) $ be a system elements in $ R $ 
	which can be extended to a regular system of parameters for $ R $. 
	Recall the abbreviations 
	$ R' := R/ (u) $,
	$ M' := M \cdot R' $,
	and $ J' := J \cdot R' $.
	Whenever we fix such a system of elements $ (u) $, we assume in the present section that 
\begin{equation}
	\label{eq:dimDir}  
	\dim(\Dir_{M'}(J')) = 0 .
\end{equation} 

	 \medskip  
	 
	 In contrast to the projected polyhedron of a pair,
	 we have to consider particular systems of generators of the ideal $ J $, so-called $ (u) $-standard bases.
	 In order to state its definition,
	 we need to recall some more notation. 
	 
	 \begin{Def}
		 Let $ f \in R $ be a non-zero element with $ f \notin (u) $
		 and let $ L \colon \IR^e \to \IR $ be a positive linear form,
		 i.e., $ L(v) = \sum_{i=1}^e  \alpha_i v_i $ for some $ \alpha_i \in \IR_+ $ and $ v = (v_1, \ldots, v_e) \in \IR^e $.
		 Let $ (y) = (y_1, \ldots, y_r) $ be a system of elements extending $ (u) $ to a regular system of parameters and let $ f = \sum_{(A,B)} C_{A,B} u^A y^B $ be an expansion as in \eqref{eq:CP}. 
		 \begin{enumerate}[(1)]
		 	\item 
		 	The {\em $ 0 $-initial form} of $ f $, denoted by $ \ini_0(f) $, is defined as the initial form of the element $ f' := f \mod (u) $ at $ M' $,
		 	i.e.,
		 	\[
		 		\ini_0(f) 
		 		= \sum_{|B| = \nu} \overline{C_{0,B}} Y^B \in \gr_{M'}(R') \cong  K[Y_1, \ldots, Y_r],
		 		\qquad
		 		\mbox{where } \ 
		 		\nu := \ord_{M'}(f')
		 	\]
		 	and $ \overline{C_{0,B}} \in K $ denotes the residue of $ C_{0,B} $ in $ K = R'/M' = R/M $. 
		 	
		 	\item 
		 	The {\em $ L $-initial form of $ f $} is defined as 
	 		\[
	 			\ini_L(f)
	 			:= 
	 			\sum_{\substack{(A,B) \, : \\ L(A) + |B| = v_L(f)}} 
	 			\overline{C_{A,B}} U^A Y^B \in \gr_{v_L}(R) \cong K[U,Y],
	 		\]
	 		where $ v_L \colon R \smallsetminus \{ 0 \} \to \IR $ is the monomial valuation determined by $ v_L(u_i) = \alpha_i $ 
	 		and $ v_L(y_j) = 1 $,
	 		for $ i \in \{ 1, \ldots, e \}, j \in \{ 1, \ldots, r \} $
	 		and 
	 		$ \gr_{v_L}(R) $ denotes the graded ring associated to $ v_L $.   
	 		\end{enumerate}
	 	For a non-zero ideal $ J \subset R $,
	 	we set 
	 	$ \ini_L (J) := (\ini_L(g) \mid g \in J \smallsetminus \{ 0 \} ) \subset \gr_{v_L}(R) $.	
	 \end{Def}

Note that 
$ v_L(f) = \inf\{ L(A) + |B| \mid C_{A,B} \neq 0 \} $
and $ \gr_{v_L}(R)  = \bigoplus_{q \in \IR_{\geq 0}} \cP_q/\cP_q^+  $,
where $ \cP_q := \{ f \in R \smallsetminus \{0\} \mid v_L(f) \geq q \} \cup \{ 0 \} $  
and $  \cP_q^+ := \{ f \in R \smallsetminus \{0\} \mid v_L(f) > q \}  \cup \{ 0 \}  $.

\begin{Def}
	\label{Def:u-stdbasis}
	A system of elements $ (f) = (f_1, \ldots, f_m ) $ is called a {\em  $(u) $-standard basis for $ J $} if there exist
	$ (y) = (y_1, \ldots, y_r ) $ extending $ (u) $ to a regular system of parameters for $ R $ 
	and a positive linear form $ L \colon \IR^e \to \IR $ such that
	\begin{enumerate}[(i)]
		\item 
		$ \ini_L(f_i) = \ini_0(f_i) $,
		for $ i \in \{ 1, \ldots, m \} $, 
		
		\item 
		$ \ini_L(J) = (\ini_0(f_1), \ldots, \ini_0(f_m)) $,
		
		\item 
		$ \ini_0(f_i) \notin (\ini_0(f_1), \ldots, \ini_0(f_{i-1})) $,
		for $ i \in \{ 2 , \ldots, m \} $,
		and
		
		\item
		$ \ord_{(Y)}(\ini_0(f_{i-1})) \leq \ord_{(Y)}(\ini_0(f_i) )  $,
		for $ i \in \{ 2 , \ldots, m \} $.   
	\end{enumerate} 
	Here, $ (y,L) $ is called a {\em reference datum} for the $ (u) $-standard basis $ (f) $.

\end{Def}

Detailed references for the notion of $ (u) $-standard bases are \cite[Chapter~2 and 7]{CJS}
and \cite[Section~2]{HiroCharPoly}. 
We only mention:

\begin{Rk}
	\begin{enumerate}[(a)]
		\item 
		There exists a $ (u) $-standard basis of $ J $ if and only if $ (u) $ is a regular $ (R/J) $-sequence by \cite[Lemma~(2.23) and Theorem~(2.24)]{HiroCharPoly}
		(see also \cite[Theorem~1.7]{CS-Compl}).

		\item 
		Further, \cite[Corollary (2.21.d)]{HiroCharPoly} implies
		that a $ (u) $-standard basis $ (f) $ of $ J $ is also a system of generators for $ J $.  
	\end{enumerate}
\end{Rk}

\begin{Def}
	\label{Def:poly} 
	Fix $ (u) $ a system of regular elements that can be extend to a regular system of parameters for $ R $.
	Assume that $ (u) $ is a regular $ (R/J) $-sequence and that \eqref{eq:dimDir} holds.
	\begin{enumerate}[(1)]
		\item
		Let $ (y)  $ be a system of elements such that $ (u,y) $ is a regular system of parameters for $ R $ 
		and
		let $ ( f ) = (f_1, \ldots, f_m ) $ be a $ ( u ) $-standard basis for $ J $.
		Set $ \nu_i := \ord_M(\ini_0(f_i)) $ and let 
		$ f_i = \sum_{(A,B)} C_{A,B,i} u^A y^B $
		be an expansion as in \eqref{eq:CP},
		for $ i \in \{ 1, \ldots, m \} $.
		The {\em projected (Hironaka) polyhedron of $ (f) $ with respect to $ (u,y) $} is defined 
		as  
		\[ 
		\Delta(f;u;y)
		:= \conv\left(
		\left\{
		\ 
		\frac{A}{\nu_i - |B|} + \IR_{\geq 0}^e 
		\ \, \bigg| \ \,   
		C_{A,B,i} \neq 0 
		\mbox{ and } |B| < \nu_i 
		\   
		\right\}
		\right)
		 \subset \IR_{\geq 0}^e 
		.
		\]
		
		\item 
		The {\em characteristic (Hironaka) polyhedron of $ J $ with respect to $ ( u ) $} is defined
		as
		\[
		\Delta(J;u) \ := \ \bigcap_{(f;y)} \Delta(f;u;y) \subset  \IR_{\geq 0}^e ,
		\]
		where the intersection ranges over all $ ( u) $-standard bases $ (f) $ of $ J $ and all system of elements $ (y) $ extending $ (u) $ to a regular system of parameters for $ R $.
	\end{enumerate}
\end{Def}

Hironaka proved that the characteristic polyhedron can be realized as a projected polyhedron for a suitable choice of the regular system of parameters and the $ ( u) $-standard basis if one passes to the completion,
see {\cite[Theorems (3.17) and (4.8)]{HiroCharPoly}}:

\begin{Thm}[Hironaka]
	\label{Thm:HiroCharPoly}
	Let $ (R, M, K) $ be an excellent regular local ring,
	$ J \subset M $ be a non-zero ideal,
	and $ (u) $ be a system of elements
	which can be extend to a regular system of parameters of $ R $.
	Assume that $ (u) $ is a regular $ (R/J) $-sequence and that \eqref{eq:dimDir} holds.
	Then, there exist $ ( \widehat f ; \widehat y ) $ 
	in $ \widehat R $ 
	such that $ (u, \widehat y ) $ is a regular system of parameters for $ \widehat R $,
	$ (\widehat f ) $  is a $ (u) $-standard basis for $ J \widehat R $,
	and 
	\[
	\Delta (\widehat f; u; \widehat y) = \Delta (J;u). 
	\]
\end{Thm}

Starting from a given $ (u) $-standard basis $ (f) $ with reference datum $ (y,L) $,
the proof of Theorem~\ref{Thm:HiroCharPoly}
alternately modifies $ (f) $ (``normalization of the generators") 
and $ (y) $ 
(``solving of vertices")
in order to eliminate vertices in the present projected polyhedron $ \Delta(f;u;y) $.
If it is possible to achieve that all vertices of  $ \Delta(f;u;y) $ are ``prepared" 
(i.e., normalized and non-solvable),
the equality $ \Delta(f;u;y) = \Delta(J;u) $ holds.
For more details on these procedures, we refer to \cite[\S3]{HiroCharPoly}, \cite[Chapter~8]{CJS}, or \cite[Section~1]{CS-Compl}.

\medskip

For principal ideals and $ e = n -1 $, 
Cossart and Piltant proved that it is not required to pass to the completion in \cite{CP-Compl}.
In \cite{CS-Compl}, this was further generalized by Cossart and the author, also taking into account contributions by Piltant in one case. 
Let us recall the precise statement which will be the key for Corollary~\ref{Cor:completion}: 

\begin{Thm}[{\cite[Theorems A, B, C]{CS-Compl}}]
	\label{Thm:CharCompl}
	Let $ (R,M,K) $, $ J \subset M $, 
	and $ (u) $ be as in 
	Theorem~\ref{Thm:HiroCharPoly}.
	Set $ X := \Spec(R/J) $. 
	Assume that at least one of the following assumptions holds:
	\begin{enumerate}[(i')]
		\item  
		$ R $ is Henselian.
		
		\item 
		$ \dim (\Rid_{M'}(J')) = \dim (\Dir_{M'}(J'))  $ or
		$ \car(K) \geq \frac{1}{2} \dim(X) + 1 $. 
		
		\item
		$ R = R_0 [y_1, \ldots, y_r]_M $ for an excellent  regular local ring $ R_0 $
		and there exists a $ (u) $-standard basis $ (f_1, \ldots, f_m ) $ of $ J $ such that $ f_i \in  R_0 [y_1, \ldots, y_r] $
		and
		$ f_i \mod (u) $ is homogeneous. 
	\end{enumerate}
	Then, there exist $ (f;y) $
	in $ R $ such that $ (u,y) $ is a regular system of parameters for $ R $,
	$ (f) $ is a $ (u) $-standard basis for $ J $, and 
	\[
		\Delta(f;u;y) = \Delta (J;u). 
	\]
\end{Thm}

\begin{Obs}
	There is no immediate connection between $ \Delta(f;u;y) $ and $ \Delta((J,b);u;y) $
	(resp.~$ \Delta(J;u) $ and $ \Delta((J,b);u) $),
	where $ b := \ord_M(J) $. 
	For example, if $ b < \nu_i $ for an $ i \geq 2 $, then possibly less points are taken into account in the construction of $ \Delta((J,b);u;y) $ (Definition~\ref{Def:poly_Jb}\eqref{it:ProjPolyJb}).
	Further, $ \Dir_{M'}(J') $ and $ \Dir_{M'}(J',b) $ can be of different dimension leading to polyhedra living in spaces of different dimensions,
	as illustrated in \cite[Example~3.16]{Sch-Id}.
\end{Obs}

\section{From polyhedra of pairs to Hironaka polyhedra}
\label{Sec:Pairs_to_Hiro}

In this section, 
we prove Theorem~\ref{Thm:PairAsHiro} by
providing an explicit method to interpret a projected polyhedron of a pair as Hironaka polyhedron. 

\medskip  

Fix an excellent regular local ring   $ (R, M, K) $ of dimension $ n $, 
a non-zero ideal $ \cI \subset M $,
and a positive integer $ b \in \IZ_+ $ with $ b \leq \ord_M(\cI) $.

\begin{Constr}
	\label{Constr:poly_same}
	Let $ (f) = (f_1, \ldots, f_m) $ be a system of generators for $ \cI $
	and let $ (z) = (z_1, \ldots, z_{ bm } ) $ be a set of independent variables.
	Consider the excellent regular local ring
	\[
		S 
		\ := \
		\begin{cases} 
		R \llbracket z \rrbracket_{\mm + ( z )} 
		& \mbox{ if $ R $ is Henselian,}
		\\
		R [ z ]_{\mm + ( z )} 
		& \mbox{ else,} 
		\end{cases}  
	\]
	whose maximal ideal is $ N := M + ( z ) \subset S $.
	We define the elements
	\[
	g_i 
	\ := \ 
	z_{b(i-1)+1} \cdots z_{bi} + f_i 
	\in S
	,
	\quad 
	\mbox{ for }
	i \in \{ 1, \ldots, m \}
	,
	\] 
	as well as the ideal $ J := (  g_1 , \ldots, g_m ) \subset N \subset S $. 
\end{Constr} 

Notice that we have $ S/N \cong K  $
and $ \gr_N(S) \cong \gr_M(R)[Z_1, \ldots, Z_{bm}] $,
where the capital letters denote the images in the graded ring, 
$ Z_k := z_k \mod N^2 $,
for $ k \in \{ 1, \ldots, b m \} $.

\begin{Lem}
	\label{Lem:g_u-std}
	Let  $ (u) = (u_1, \ldots, u_e) $ be a system of elements in $ R $ which can be extended to a regular system of parameters for $ R $
	and such that \eqref{eq:dimDirId} holds.
	Using the notation of Construction~\ref{Constr:poly_same},
	we have:
	\begin{enumerate}[(1)]
		\item 
		\label{it:initial}
		$ 
		\ini_{N} (g_i) 
		= Z_{b(i-1) +1} \cdots Z_{b i } + \ini_M(f_i,b) ,
		$
		for $ i \in \{1 , \ldots, m \} $.
		
		\item 
		\label{it:rid_dir}
		$ \Rid_{N'} (J') \cong \Rid_{M'}(\cI',b) $
		and
		$ \Dir_{N'} (J') \cong \Dir_{M'}(\cI',b) $,
		where $ N' := N \cdot S' $ and $  J' := J \cdot S' $ for $ S' := S/(u) $.
			
		\item 
		\label{it:stdbasis}
		$ (g) = (g_1, \ldots, g_m) $ is a $ (u) $-standard basis for $ J $. 
		
	\end{enumerate}
\end{Lem}

\begin{proof}
	Since $ \ord_M(f_i) \geq b $,
	we get $ \ord_N(g_i) = b $. Hence, \eqref{it:initial} follows from Construction~\ref{Constr:poly_same}
	by applying the definition of the initial forms (Definitions~\ref{Def:ini}\eqref{it:ini} and~\ref{Def:ini_b})
	
	Let $ (Y) = ( Y_1, \ldots, Y_r ) $ be a system of elements such that the ideal of the directrix is $ I({\Dir_{M'}(\cI',b)}) = (Y) $
	and $ (\sigma) = (\sigma_1, \ldots, \sigma_\tau) $ be additive polynomials in $ \gr_{M'}(R') $ such that the ideal of the ridge is $ I({\Rid_{M'}(\cI',b)}) = (\sigma) $.
	Part~\eqref{it:initial} implies
	$ I(\Dir_{N'}(J')) = (Y,Z) $
	and 
	$ I(\Rid_{N'}(J')) = (\sigma,Z) $.
	Thus, \eqref{it:rid_dir} follows.
	
	Consider the linear form $ L \colon \IR^e \to \IR $ given by $ L(v)= 2 \sum_{i=1}^e v_i  $
	for $ v = (v_1, \ldots, v_e) $. 
	We have $ v_L(g_i) = b $ and $ \ini_L(g_i)= \ini_0 (g_i) $.
	Since the monomial $ Z_{b(i-1) +1} \cdots Z_{b i } $ only appears in $ \ini_0 (g_i) $, but not in $ \ini_0 (g_{i'}) $ for $ i' \neq i $, 
	we have 
	$ \ord_{{(Y,Z)}} (\ini_0(g_{i-1})) = \ord_{{(Y,Z)}} (\ini_0(g_{i-1})) = b $
	and
	$ \ini_0 (g_i ) \notin (\ini_0(g_1), \ldots, \ini_0(g_{i-1})) $ 
	for all $ i \in \{ 2, \ldots, m \} $. 
	Finally, let 
	$ h \in J $.
	Expand $ h = \sum_{i=1}^m \phi_i g_i $ for $ \phi_i \in S $.
	If $ v_L(h) = \min \{ v_L(\phi_i g_i) \mid i \in \{ 1, \ldots, m \} \} $, then $ \ini_L(h) = \sum_{i=1}^m [\phi_i]_{d-b} \ini_0(g_i) \in (\ini_0(g_1), \ldots, \ini_0(g_m)) $,
	where we define for $ \phi $ and $ k $ with $ v_L(\phi) \geq k $, 
	\[ 
		[\phi]_k := \begin{cases}
			\ini_L(\phi) &  \mbox{if } v_L(\phi) = k ,
			\\[5pt]
			0 & \mbox{if } v_L(\phi) > k 
		\end{cases} 
	\] 
	On the other hand, if $ v_L(h) > \min \{ v_L(\phi_i g_i) \mid i \in \{ 1, \ldots, m \} \} $,
	then $ \sum_{i=1}^m [\phi_i]_{d-b} \ini_0(g_i) \equiv 0 $ cancels.
	Since the monomial $ Z_{b(i-1) +1} \cdots Z_{b i } $ appears in $ \ini_0(g_i) $ and not in $ \ini_0(g_{i'}) $ for $ i' \neq i $,
	we must have $  [\phi_i]_{d-b} \in (\ini_0(g_{i'}) \mid i' \neq i) $ to have this cancellation. 
	Hence, also in this case, we get
	$ \ini_L(h) \in (\ini_0(g_1), \ldots, \ini_0(g_m)) $.	
	In summary, $ (g )$ is a $ ( u)$-standard basis with reference datum $ ((y,z),L )$,
	i.e., Part~\eqref{it:stdbasis} holds.  
\end{proof}

\begin{Thm}
	\label{Thm:poly_same}
	Let  $ (u) = (u_1, \ldots, u_e) $ be a system of elements in $ R $ which can be extended to a regular system of parameters for $ R $
	and such that \eqref{eq:dimDirId} holds.
	Let $ (y) = (y_1, \ldots, y_r) $ be a system of element in $ R $ such that $ (u,y) $ is a regular system of parameters for $ R $.
	Using the notation of Construction~\ref{Constr:poly_same}, 
	we have:
		\begin{enumerate}[(1)]
		\item 
		\label{it:polysame}
		The projected polyhedra
		coincide,
		$
		\Delta ((\cI,b);u;y) 
		 = 
		\Delta(g;u; (y,z))
		$.
		
		\item 
		\label{it:polysame_char}
		The characteristic polyhedra
		coincide,
		$
		\Delta((\cI,b);u)
		= 
		\Delta(J;u).
		$
	\end{enumerate}
\end{Thm}

\begin{proof}  
	The equality of projected polyhedra is a consequence of the definition of $ (g) = (g_1, \ldots, g_m) $ (Construction~\ref{Constr:poly_same}).
	Hence, \eqref{it:polysame} holds.
	
	Let us come to Part~\eqref{it:polysame_char}.
		Fix $ j \in \{ 1, \ldots, b m \} $. 
		Let $ i \in \{ 1, \ldots, m \} $ be such that $ j \in \{ b(i-1) + 1, \ldots, b i \} $. 
		The monomial $ {z_{b(i-1) + 1} \cdots z_{bi}}/{z_j} $ determines a differential operator $ \cD_j $ of order $ b-1 $ on $ S $ with the property
		$ \cD_j (f_i) = z_j $.
		So, $ \Spec(S/(z_1, \ldots, z_{bm})) $ has maximal contact with $ \Spec(S/J) $ at $ \Spec(S/N) $.  
		This implies that no changes in $ ( z) $ are required to determine the characteristic polyhedron $ \Delta(J;u) $
		from the given data $ (g;u;(y,z)) $
		by \cite{CosBulletin}.
		
		By choosing an appropriate ordering on the parameters $ (u,y,z) $, the leading monomial of $ \ini_N(g_i) $ is $ Z_{b(i-1) +1} \cdots Z_{bi } $ for all $ i \in \{ 1, \ldots, m \} $. 
		There is no monomial divisible by $ z_{b(j-1) +1} \cdots z_{bj } $
		in an expansion of $ f_i = g_i - z_{b(i-1) +1} \cdots z_{bi } $ as in \eqref{eq:CP},
		for every $ i ,j \in \{ 1, \ldots, m \} $.  
		This provides that the system of generators $ (g) $ is normalized at every vertex of $ \Delta(g;u;(y,z)) $ in the sense of~\cite[Definition~(3.11)]{HiroCharPoly},
		see also ~\cite[Definition~1.13]{CS-Compl}. 
		Furthermore, since we only have to make changes in $ (y) $ (and not in $(z)$),
		the leading monomial is not modified along theses changes 
		and they do not create new monomials involving $ (z) $. 
		Therefore, $ (g) $ being normalized at every vertex of the respective projected polyhedron is stable under changes in $ (y) $. 
		
		In conclusion, we only have to perform changes in $ (y) $ in order to determine $ \Delta(J;u) $ from $ \Delta(g;u;(y,z)) $. 
		Let $ (w) = (w_1, \ldots, w_r) $ be a system of elements extending $ (u) $ to a regular system of parameters
		such that $ \Delta (g;u; (w,z)) = \Delta (J;u) $ holds.
		We claim that the equality $ \Delta ((\cI,b);u;w) = \Delta ((\cI,b);u) $ follows.
		Assume this is not the case.
		Then there must be a strict inclusion $ \Delta ((\cI,b);u;\widetilde w) \subsetneq \Delta ((\cI,b);u;w) $ for a system of elements  $ (\widetilde w) = (\widetilde w_1, \ldots, \widetilde w_r) $ such that $ (u,\widetilde w) $ is a regular system of parameters.
		By \eqref{it:polysame},
		we have 
		\[  
		\Delta (g;u; (\widetilde w,z))
		= 
		\Delta ((\cI,b);u;\widetilde w) 
		\subsetneq  
		\Delta ((\cI,b);u;w)
		= 
		\Delta (g;u; (w,z))
		= 
		\Delta (J;u)  
		\]
		which is a contradiction since 
		$ \Delta(J;u) = \Delta (g;u; (\widetilde w,z)) \cap \Delta(J;u) $ 
		(Definition~\ref{Def:poly}).  
\end{proof}

\medskip 

We are now ready to prove the main results formulated in the introduction. 

\begin{proof}[Proof of Theorem~\ref{Thm:PairAsHiro}]
	Let $ (\cI,b) $ be a pair on an excellent regular local ring $ R $
	and let $ (u) = (u_1, \ldots u_e) $ be a system of elements such that \eqref{eq:dimDirId} holds. 
	Let $ (f_1, \ldots, f_m) $ be a system of generators for $ \cI $ 
	and apply Construction~\ref{Constr:poly_same} to obtain the excellent regular local ring
	$ S  $ with $ N = M + (z) $
	and the ideal $ J = (g_1, \ldots, g_m) \subset S $. 
	We have $ S/N \cong K $, $ R \subseteq S $, and  
	the desired equality
	$ \Delta((\cI,b);u) = \Delta(J;u) $ holds by Theorem~\ref{Thm:poly_same}\eqref{it:polysame_char}.
\end{proof}

\begin{proof}[Proof of Corollary~\ref{Cor:completion}]
	Let the notation be as in the proof of Theorem~\ref{Thm:PairAsHiro} above. 
	We claim that the assumptions (i), (ii), (iii) on $ (\cI,b) $, $ (f) $, and $ R $ of Corollary~\ref{Cor:completion} 
	imply the respective counterpart (i'), (ii'), (iii') of Theorem~\ref{Thm:CharCompl} for the constructed 
	$ J $, $ (g) $, and $ S $:
	\begin{enumerate}[(i)]
		\item 
		If $ R $ is Henselian, then $ S = R \llbracket z \rrbracket_{\mm + ( z )} $
		which is Henselian
		by \cite{Sankaran}, 
		i.e., (i') holds for $ S $. 
		
		\item 
		Assume that $ \dim (\Rid_{M'}(\cI',b)) = \dim (\Dir_{M'}(\cI',b)) $. 
		Then, Lemma~\ref{Lem:g_u-std}\eqref{it:rid_dir} leads to the equality
		$ \dim (\Rid_{N'}(J')) = \dim (\Dir_{N'}(J'))  $.
		
		On the other hand, 
		if we
		set $ \cX := \Spec (R/\cI) $ and $ X := \Spec(S/J) $,
		then we have $ \dim(\cX) + \dim(S)-\dim(R)
		= \dim(X) $ by Construction~\ref{Constr:poly_same}.  
		Thus,
		$ \car(K) \geq \frac{\dim(\cX) + \dim(S)-\dim(R)}{2}  + 1 $ implies $ \car(K) \geq \frac{1}{2} \dim(X) + 1 $. 
		We deduced (ii').

		\item 
		Suppose that $ R $ is of the form $ R_0 [y]_M $ for an excellent regular local ring $ R_0 $
		and that there exists a system of generators $ (f_1, \ldots, f_m ) $ of $ \cI $ such that $ f_i \in  R_0 [y] $ and
		$ f_i \mod (u) $ is zero or homogeneous of degree $ b $.
		Using these generators for Construction~\ref{Constr:poly_same},
		we obtain polynomials $ g_i \in R_0[y,z] $ with $ g_i \mod (u) $ homogeneous. 
		Since $ S = R_0 [y,z]_N $ (since $ R $ is not Henselian in this case), 
		assumption (iii') is true. 
	\end{enumerate}

	In conclusion, if the assumptions (i)--(iii) of Corollary~\ref{Cor:completion} hold, 
	then there exist generators
	$ (\overline g) $ for $ J $ in $ S $
	and $ (\overline y ) $ extending $ (u,z) $ to a regular system of parameters for $ S $ such that 
	$ \Delta (\overline g; u ; (\overline y, z)) = \Delta (J;u) $ 
	by Theorem~\ref{Thm:CharCompl}.
	Theorem~\ref{Thm:poly_same} provides the desired equality without passing to completion:
	$
		\Delta ((\cI,b);u;\overline y) 
		= 
		\Delta (\overline g; u ; (\overline y, z)) 
		=  
		\Delta (J;u) 
		= 
		\Delta ((\cI,b);u) .
	$
\end{proof}

\medskip

	Construction~\ref{Constr:poly_same} is one way to draw the discussed connection between the two types of polyhedra. 
	Of course, there are alternative constructions, for example requiring fewer variables, 
	e.g.: 
	Let $ p = \car(K) $. 
	If $ \gcd(b,p) = 1 $, then we could introduce $ \widetilde{g_i} := z_i^b + f_i $ for $ i \in \{ 1, \ldots, m \} $.
	If $ \gcd(b,p) = p $,
	choose $ c $ with $ 0 < c < p $
	and define 
	$ \widetilde{g_i} := z_{2i-1}^c z_{2i}^{b-c}  + f_i $ for $ i \in \{ 1, \ldots, m \} $.
	Using analogous arguments as in the proof of Theorem~\ref{Thm:poly_same}, 
	one could deduce the connection between the respective polyhedra.
	
	In Remark~\ref{Rk:Alternative_CP}, we outline another alternative method 
	in the essential case $ b = \ord_M(\cI) $
	based on
	\cite{CPS_prin}.

\begin{Obs}
	\label{Obs:resolve}
	Suppose $ b = \ord_M(\cI) $. 
	Despite $ \dim(\Spec(S/J)) > \dim(\Spec(R/\cI)) $, 
	it is possible to draw a connection between the tasks to construct a desingularization of $ (\cI, b) $
	and to partially resolve the singularities of $ \Spec (S/J) \subset \Spec(S) $.  
	The key result for this is that
	the singular locus of $ (\cI, b) $
	(which is the locus of points where $ \cI $ has order at least $ b $)
	and the locus of maximal order for $ J $ are isomorphic and this equality is stable under blow-ups in regular centers contained in the latter locus
	as long as the transform of $ ( \cI,b ) $ is not resolved.   
	In particular, the dimension of the irreducible components of maximal order locus of $ J $ are bounded by the dimension of $ \Spec(R/\cI) $. 
	
	Therefore, if there is a sequence of blow-ups as above such that the maximal order of the strict transform of $ J $ becomes strictly smaller than $ b $,
	then the same sequence of blow-ups resolves the pair $ (\cI,b) $, an vice versa. 
	
	Let us highlight that 
	by \cite[Theorem~6.28]{CJS} 
	there exists a partial desingularization result
	for arbitrary dimensional schemes 
	with restrictions on the dimensions of the directrix and the ``locus of worst singularities"
	which corresponds to the maximal order locus in our given setting. 
	We do not address further details in this direction, but we mention that
	a similar statement is the core for the principalization theorem in \cite{CPS_prin}.
\end{Obs}

\begin{Rk}[An alternative construction]
	\label{Rk:Alternative_CP}
	Let $ (f) = (f_1, \ldots, f_m ) $ be a system of generators for $ \cI $
	and
	assume that $ b = \ord_M(\cI) $.
	Without loss of generality, we have $ b = \ord_M(f_1) = \cdots = \ord_M(f_\ell) < \ord_M(f_{\ell+1}) \leq \cdots \leq \ord_M(f_m) $, for some $ \ell \in \{ 1, \ldots, m \} $.
	In \cite[Lemma~2.4 and its proof]{CPS_prin}, the resolution of the pair $ (\cI, b) $ is connected to an order reduction of the hypersurface $ \Spec(R/(\widetilde{g})) $ (living in the same ambient space) 
	where
	\[
		\widetilde g := \prod_{i =1}^\ell f_i 
		\cdot 
		\prod_{i = \ell+1}^m (f_1 + f_i).
	\]
	
	We claim that the analog of Theorem~\ref{Thm:poly_same} holds for $ \widetilde g $ and the principal ideal $ \widetilde J := (  \widetilde g ) $,
	i.e.,
	$ \Delta ((\cI,b);u;y) = \Delta(\widetilde g;u;y) $
	and 
	$ \Delta ((\cI,b);u) = \Delta( \widetilde J;u) $.
	As this does not lead to new insights compared to Theorem~\ref{Thm:poly_same}
	(expect for a slight improvement of the bound on the characteristic of the residue field in  assumption (ii) of Corollary~\ref{Cor:completion}),
	we do not pursue this question here
	and leave it open instead.
\end{Rk}

\end{document}